\documentclass[11pt]{article}

\usepackage[a4paper,margin=1in]{geometry}
\usepackage{amsmath,amssymb,amsthm,mathtools}
\usepackage{array,booktabs,tabularx,needspace}
\usepackage{enumitem}
\usepackage{hyperref}
\usepackage{microtype}

\hypersetup{
  colorlinks=true,
  linkcolor=blue,
  citecolor=blue,
  urlcolor=blue,
  pdftitle={A Negative Answer to the Relative Invariant Subspace Problem for Type II and III Factors},
  pdfauthor={Tsz-Kin Chan},
  pdfsubject={Relative invariant projections in factors with separable predual}
}
\newtheorem{theorem}{Theorem}[section]
\newtheorem{proposition}[theorem]{Proposition}
\newtheorem{lemma}[theorem]{Lemma}

\theoremstyle{remark}
\newtheorem{remark}[theorem]{Remark}
\numberwithin{equation}{section}
\newcommand{\C}{\mathbb C}
\newcommand{\N}{\mathbb N}
\newcommand{\Z}{\mathbb Z}
\newcommand{\B}{\mathcal B}
\newcommand{\cA}{\mathcal A}

\newcommand{\vot}{\mathbin{\overline\otimes}}
\newcommand{\id}{\mathrm{id}}
\newcommand{\II}{\mathrm{II}}
\newcommand{\III}{\mathrm{III}}
\newcommand{\Lat}{\operatorname{Lat}}
\newcommand{\Proj}{\operatorname{Proj}}

\newcommand{\one}{\mathbf 1}
\newcommand{\norm}[1]{\lVert#1\rVert}
\newcommand{\ip}[2]{\langle #1,#2\rangle}
\newcommand{\loc}[2]{\href{#1}{#2}}

\newcommand{\HH}{\mathcal H}
\newcommand{\U}{\mathcal U}
\newcommand{\E}{\mathbb E}
\newcommand{\Ad}{\operatorname{Ad}}
\newcommand{\uw}{\xrightarrow{\mathrm{uw}}}

\newcommand{\T}{\mathbb T}
\newcommand{\tr}{\operatorname{tr}}
\newcommand{\sot}{\xrightarrow{\mathrm{s}}}

\title{A Negative Answer to the Relative Invariant Subspace Problem for Type II and III Factors}
\author{Tsz-Kin~Chan\thanks{Department of Mathematical Sciences, KAIST, Daejeon,
  34141, Korea \newline email: \href{mailto:tkchan@kaist.ac.kr}{\texttt{tkchan@kaist.ac.kr}}}}
\date{12 December 2026}

\begin{document}

\maketitle

\begin{abstract}
We show that every factor \(M\) of type \(\II\) or \(\III\) with separable
predual contains a nonzero quasinilpotent contraction \(T\) whose only
invariant projections in \(M\) are \(0\) and \(1\). In the finite case we
place a weighted irrational rotation in a coarse hyperfinite subfactor.
A trace inequality for the moduli of selected powers forces every invariant
projection to belong to that subfactor. In the properly infinite case
we use a single generator of the CAR algebra. We choose its representation
so that conjugations by certain binary signs converge ultraweakly to a
conditional expectation. Polynomial approximation at the two endpoints
of the finite blocks then excludes additional invariant projections
in the ambient factor.
\end{abstract}

\section{The relative invariant subspace problem}\label{sec:intro}

Let \(M\subseteq\B(H)\) be a complex von Neumann algebra. For \(T\in M\) set
\[
 \Lat_M(T)=\{p\in\Proj(M):(1-p)Tp=0\}.
\]
For separable \(H\), Haagerup \cite[\S6, Problem~6.2]{haa} asks whether
\(\Lat_M(T)\) always contains a projection other than \(0\) and \(1\).
The equation means that \(pH\) is invariant under \(T\). If \(pT=Tp\),
then \(pH\) reduces \(T\). In both cases we require \(p\in M\).

\Needspace{6\baselineskip}
\begin{theorem}\label{thm:main}
Let \(M\) be a factor of type \(\II\) or \(\III\) with separable predual.
There is a nonzero contraction \(T\in M\) such that
\begin{equation}\label{eq:main}
 \lim_{n\to\infty}\norm{T^n}^{1/n}=0,\qquad
 \Lat_M(T)=\{0,1\}.
\end{equation}
One may choose \(T\) in a hyperfinite subfactor of \(M\) admitting a
faithful normal conditional expectation from \(M\).
\end{theorem}

In particular, the conclusion holds for \(L(\mathbb F_2)\) and for every
free group factor on a finite or countably infinite set of at least two
generators. We use two fixed operators. In the \(\II_1\) case the operator
is the measurable weighted rotation of \cite[(3.4)]{oai}. In the
\(\II_\infty\) and \(\III\) cases a single element of the CAR algebra
suffices, as specified in Theorem~\ref{thm:proper}.

\paragraph{Earlier results.}
In a \(\II_1\) factor the theorem of Haagerup and Schultz \cite{hs}
gives a nontrivial invariant projection whenever the Brown measure
of \(T\) is not a point mass. A quasinilpotent operator has Brown measure
\(\delta_0\). Within this class both behaviors occur. Dykema and Haagerup
\cite{dt} obtained nontrivial hyperinvariant subspaces for the
quasinilpotent DT-operator. OpenAI \cite{oai} constructed weighted
irrational rotations with no nontrivial invariant projections in the
hyperfinite \(\II_1\) factor. We use the intermediate measurable weight
in Theorem~5.2 of that paper. Its logarithm is a sum of step functions
whose frequencies have a common divisor on each tail.

For properly infinite factors our starting point is the coupled-block
construction of Claude \cite{claude} for \(\ell^2\) and the analysis of its
iteration by Badea \cite{badea}. In \cite{chan} we constructed a generator
of the CAR algebra and represented it in each prescribed hyperfinite
factor of type \(\II_\infty\) or \(\III\) with separable predual. In those
representations the operator generates the factor and has only trivial
invariant projections in it. Nayak \cite{nayak} obtained weighted-shift
examples in the hyperfinite factors of types \(\II\) and \(\III\) by
adjoining a nonsingular dynamical system to a weighted rotation.

\paragraph{Passing to a larger factor.}
If \(A\subset M\) and \(T\in A\), then \(\Lat_A(T)=\Lat_M(T)\cap A\).
The inclusion can add invariant projections. For example, under the
embedding \(x\mapsto x\otimes1\), every \(1\otimes q\) reduces the image
of \(T\). We choose the embedding and then test an arbitrary projection
of the larger algebra. In a nonhyperfinite factor the hyperfinite
subfactor containing our example is necessarily proper. The question
of finding such a \(T\) with \(W^*(T)=M\) is separate.

Section~\ref{sec:finite} treats the finite case. Its main step is a
trace comparison that uses the one-sided invariance equation to obtain
asymptotic commutation with spectral projections. Section~\ref{sec:criterion}
gives a second criterion, which applies to projections of arbitrary
trace, and derives the polynomial estimates for the CAR example.
Section~\ref{sec:signs} constructs the required conjugations from a
Cartan subalgebra which remains maximal abelian in the larger algebra.
Section~\ref{sec:structure} constructs these inclusions and completes
the proof. We discuss the separability assumption in
Section~\ref{sec:separability}.

We call a unital inclusion \(P\subset B\) \emph{expected} if there is
a faithful normal conditional expectation \(E_P:B\to P\).
We write \(\uw\) for ultraweak convergence and \(s(b)\) for the support
of a positive operator \(b\). All tensor products of von Neumann
algebras are spatial.

\section{Moduli of powers in a finite factor}\label{sec:finite}

Let \((M,\tau)\) be a finite factor with normalized trace and put
\(\norm{x}_2=\tau(x^*x)^{1/2}\). For a subfactor \(P\subset M\) we
use the trace-preserving expectation \(E_P\).
The inclusion is coarse if \(L^2(M)\ominus L^2(P)\), as a \(P\)-bimodule,
is a direct sum of copies of \(L^2(P)\otimes L^2(P)\), with left
multiplication on the first leg and right multiplication on the second.
The proof below also applies to a sub-bimodule of such a sum.

\paragraph{A trace comparison.}
Suppose \(h\ge0\) is large on the range of \(e\) and small on its
orthogonal complement. If \(hp\) has range in \(qH\), we compare the
overlaps of \(e\) with \(p\) and \(q\). The term measuring the failure of
\(p\) and \(e\) to commute will be needed even when these overlaps have
the same limit.

\begin{lemma}\label{lem:trace}
Let \(e,p,q\in\Proj(M)\), let \(h\in M_+\) commute with \(e\), and assume
\[
 he\ge A e,\qquad \norm{h(1-e)}\le b,\qquad A>0.
\]
Then
\begin{equation}\label{eq:trace}
 \frac12\norm{[p,e]}_2^2
 \le \tau(eq)-\tau(ep)
 +\frac{2}{A^2}\big(\norm{(1-q)hp}_2+b\big)^2.
\end{equation}
\end{lemma}

\begin{proof}
Set \(z=pep\) and \(k=2z-z^2\). Then \(0\le k\le1\), and the polar
decomposition \(y=hep=w|y|\) gives
\[
 k\le2z\le 2A^{-2}y^*y.
\]
Hence \(s(k)\le w^*w\). Since \(ww^*\le e\), the operator \(c=wkw^*\)
satisfies \(0\le c\le e\) and \(c\le2A^{-2}yy^*\). Moreover
\[
 \tau(c)=\tau(k)=\tau(ep)+\tau(z-z^2)
        =\tau(ep)+\frac12\norm{[p,e]}_2^2,
\]
where \(\tau(z-z^2)=\norm{(1-p)ep}_2^2\).
It follows that
\[
 \tau(eq)\ge\tau(cq)
   =\tau(c)-\tau((1-q)c)
   \ge\tau(c)-2A^{-2}\norm{(1-q)y}_2^2 .
\]
Use \(y=hp-h(1-e)p\) to conclude.
\end{proof}

\begin{proposition}\label{prop:finite}
Let \(P\subset M\) be coarse and \(T\in P\). Suppose that for positive
integers \(n_j\) we have \(T^{n_j}=u_jh_j\), where \(u_j\in\U(P)\)
and \(h_j\in P_+\). Suppose \(e_j\in\Proj(P)\) commute with \(h_j\) and
satisfy
\begin{align}
 h_je_j&\ge A_je_j,\qquad \norm{h_j(1-e_j)}\le b_j,\qquad
 A_j>0,\qquad b_j/A_j\longrightarrow0,\label{eq:tworanges}\\
 e_j&\uw t1,\qquad u_je_ju_j^*\uw t1,\qquad 0<t<1.\label{eq:twolimits}
\end{align}
Then \(\Lat_M(T)=\Lat_P(T)\). More precisely, for each fixed
\(p\in\Proj(M)\),
\begin{equation}\label{eq:defect}
 \liminf_{j\to\infty}\frac{\norm{(1-p)T^{n_j}p}_2}{A_j}
 \ \ge\ \sqrt{\frac{t(1-t)}{2}}\ \norm{p-E_P(p)}_2 .
\end{equation}
\end{proposition}

\begin{proof}
For \(\xi\in L^2(M)\ominus L^2(P)\), we have
\begin{equation}\label{eq:coarse}
 \norm{e_j\xi-\xi e_j}_2^2\longrightarrow 2t(1-t)\norm{\xi}_2^2 .
\end{equation}
Indeed on a coarse summand the left and right actions of \(e_j\) are
commuting projections on different tensor legs. Each converges weakly
to \(tI\). Their product converges weakly to \(t^2I\) by factorization
of matrix coefficients on elementary tensors, followed by density and
uniform boundedness. Expanding the square of the difference gives
\eqref{eq:coarse}.

For \(x=p-E_P(p)\), the commutators of \(e_j\) with \(x\) and with
\(E_P(p)\) are orthogonal. Thus
\[
 \liminf_j \frac12\norm{[p,e_j]}_2^2\ge t(1-t)\norm{x}_2^2 .
\]
Apply Lemma~\ref{lem:trace} with \(q_j=u_j^*pu_j\). We have
\[
 \tau(e_jq_j)-\tau(e_jp)=\tau\big(p(u_je_ju_j^*-e_j)\big)\to0,\qquad
 \norm{(1-q_j)h_jp}_2=\norm{(1-p)T^{n_j}p}_2 .
\]
Now \eqref{eq:trace} and \eqref{eq:tworanges} give \eqref{eq:defect}.
If \(p\) is invariant under \(T\), it is invariant under every positive
power, so \(x=0\).
\end{proof}

\paragraph{A sequence of powers of the measurable rotation.}
Let \(\T=\mathbb R/\Z\) have Haar probability measure \(\mu\), fix an
irrational \(\theta\), and put \(\sigma x=x+\theta\). In the tracial
irrational rotation factor \(R\), use the unitaries \(U,V\) satisfying
\(VU=e^{2\pi i\theta}UV\). Identify \(W^*(V)\) with \(L^\infty(\T,\mu)\)
so that \(U^*g(V)U=(g\circ\sigma)(V)\).

Take the full parameter sequence of \cite[Prop.~2.3]{oai}. We recall
the properties used to select powers. The blocks \(J_s\) are consecutive
and have lengths \(m_s\). The positive integers \(q_i\) increase strictly,
\(q_i\mid q_{i+1}\), and with \(v_i(x)=\{q_ix\}\) and
\(\alpha_i=\{q_i\theta\}\) one has
\begin{equation}\label{eq:parameter}
 \frac1{m_sK_s}<\alpha_i<\frac2{m_sK_s}\quad(i\in J_s),\qquad
 K_{s+1}=\left\lceil m_s^{3m_s/4}\right\rceil>2K_s .
\end{equation}
Also \(m_s\ge\max(2^s,K_s,200)\), and the costs \(C_s\) are nondecreasing
with \(K_s^2\le C_s\le m_s^2\). These bounds follow from
\cite[(2.7)--(2.9)]{oai}. Define
\begin{equation}\label{eq:rotation}
 T=Uf(V),\qquad
 f(x)=\exp\left(-\sum_{s\ge1}C_s
                 \sum_{i\in J_s}\lfloor v_i(x)+\alpha_i\rfloor\right).
\end{equation}
This is the measurable weight of \cite[(3.4)]{oai}. The conclusion
\(\Lat_R(T)=\{0,1\}\) is \cite[Thm.~5.2]{oai}. We use this conclusion
for the original parameters, including the conditions from that paper
which are not needed for the next lemma.

\begin{lemma}\label{lem:rotation}
The operator in \eqref{eq:rotation} is a nonzero quasinilpotent
contraction. It satisfies \eqref{eq:tworanges} and \eqref{eq:twolimits}
with \(u_j=U^{n_j}\) and \(t=1/2\).
\end{lemma}

\begin{proof}
The sum of the measures of the sets \(\{v_i\ge1-\alpha_i\}\) is
bounded by \(2\sum_s K_s^{-1}<\infty\). Thus \(0<f\le1\) almost
everywhere. Let \(g_l\) be the sum defining \(-\log f\) through block
\(l\). Since \(\int g_l\,d\mu\ge\sum_{s\le l} C_s/K_s\to\infty\),
uniform convergence of the rotation averages of each fixed step
function \(g_l\) gives
\[
 \limsup_{n\to\infty}\norm{T^n}^{1/n}
 \le \lim_{n\to\infty}
 \exp\left(-\inf_x\frac1n\sum_{r=0}^{n-1}g_l(\sigma^r x)\right)
 =\exp\left(-\int g_l\,d\mu\right).
\]
The uniform convergence follows by bounding a step function with
finitely many discontinuities above and below by continuous functions
of arbitrarily close integrals and using unique ergodicity. Let \(l\to\infty\).

For every positive \(n\), \(T^n=U^nF_n(V)\), where
\begin{equation}\label{eq:floor}
 F_n(x)=\prod_{r=0}^{n-1} f(\sigma^r x)
       =\exp\left(-\sum_s C_s\sum_{i\in J_s}
                     \lfloor v_i(x)+n\alpha_i\rfloor\right).
\end{equation}
Indeed the \(r\)-th integer part for the \(i\)-th coordinate equals
\(\lfloor v_i(x)+(r+1)\alpha_i\rfloor-\lfloor v_i(x)+r\alpha_i\rfloor\).
For \(j\ge1\) let
\[
 H_j=\bigcup_{s\ge j}\bigcup_{i\in J_s}\{v_i\ge1-\alpha_i\},\qquad
 G_{j,n}=\bigcup_{r=0}^{n-1}\sigma^{-r}H_j.
\]
By \eqref{eq:parameter}, \(0<\mu(H_j)\le4/K_j\). Choose the first
\(n_j\ge1\) for which \(\mu(G_{j,n_j})\ge1/2\). Such an integer exists
by ergodicity. The last translate adds at most \(\mu(H_j)\), so
\(e_j=\one_{\T\setminus G_{j,n_j}}(V)\) satisfies
\[
             \tfrac12-4/K_j\le\tau(e_j)\le\tfrac12 .
\]
Writing \(q=q_{\min J_j}\), every set in the union defining
\(G_{j,n_j}\) is invariant under translation by \(1/q\).
This holds also for the translate defining \(U^{n_j}e_jU^{-n_j}\).
Since \(q\to\infty\), each fixed nonconstant Fourier coefficient of both
indicators eventually vanishes. Density of trigonometric polynomials
in \(L^1(\T)\) gives \eqref{eq:twolimits}. Normal functionals on any
ambient algebra restrict to normal functionals on the circle algebra.

Finally put
\[
 L_j=\sum_{s<j}m_s C_s,\qquad
 c_j=\exp\left(-\sum_{s<j}C_s\sum_{i\in J_s}
                                  \lfloor n_j\alpha_i\rfloor\right)>0.
\]
For \(s<j\), subtracting \(\lfloor n_j\alpha_i\rfloor\) from the
integer part in \eqref{eq:floor} leaves zero or one. All costs from the
tail vanish off \(G_{j,n_j}\), whereas on \(G_{j,n_j}\) at least one hit
costs at least \(C_j\). Hence for \(h_j=F_{n_j}(V)\) we may take
\[
                 A_j=c_je^{-L_j},\qquad b_j=c_je^{-C_j}.
\]
Since \(m_s\) increases, \(L_j\le(j-1)m_{j-1}^3\) for \(j\ge2\).
By \eqref{eq:parameter}, \(C_j\ge K_j^2\ge m_{j-1}^{3m_{j-1}/2}\).
Thus \(C_j-L_j\to\infty\), proving \eqref{eq:tworanges}.
\end{proof}

\begin{proof}[Proof of Theorem~\ref{thm:main} for type \(\II_1\)]
By Popa's coarse decomposition theorem \cite[Thm.~1.1]{coarse}, \(M\)
contains a coarse copy of the hyperfinite \(\II_1\) factor \(R\).
Place \eqref{eq:rotation} in this copy. Lemma~\ref{lem:rotation} and
Proposition~\ref{prop:finite} give \(\Lat_M(T)=\Lat_R(T)=\{0,1\}\).
\end{proof}

\begin{remark}\label{rem:free}
For \(L(\mathbb F_2)\) one can take the first component of
\(R*R\cong L(\mathbb F_2)\) \cite{dykema}. In the free product Hilbert
space, remove the optional first and last letters from the first component
of a reduced word containing a letter from the second component.
The remaining word starts and ends in the second component.
If \(\mathcal K\) is the closed span of these remaining words, left and
right multiplication give the bimodule decomposition
\[
 L^2(R*R)\ominus L^2(R)\cong L^2(R)\otimes\mathcal K\otimes L^2(R).
\]
In particular \eqref{eq:defect} holds with constant \(1/(2\sqrt2)\)
for every fixed projection of \(L(\mathbb F_2)\). The weak limits used in
its proof need not be uniform over projections varying with \(j\).
\end{remark}

\section{Analytic polynomials in the properly infinite case}\label{sec:criterion}

Let \(\cA=\bigotimes_{j\ge1}M_2(\C)\) denote the CAR algebra and let
\(a\) be the quasinilpotent contraction of \cite[Prop.~2.2]{chan}.
We prove the following more precise form of the properly infinite
part of Theorem~\ref{thm:main}.

\begin{theorem}\label{thm:proper}
For every factor \(M\) of type \(\II_\infty\) or \(\III\) with separable
predual there is a unital injective \(*\)-homomorphism
\(\iota:\cA\to M\) such that \(T=\iota(a)\) satisfies \eqref{eq:main}
and \(W^*(T)\) is an expected hyperfinite subfactor of \(M\).
When \(M\) is of type \(\II_\infty\) or \(\III_\lambda\) with
\(0<\lambda\le1\), we can take \(W^*(T)\) of type \(\II_\infty\).
\end{theorem}

The proof occupies the rest of this section and the next two sections.
We first give a criterion that allows the invariant projection to have
arbitrary trace.

\begin{proposition}\label{prop:transfer}
Let \(E:M\to A\) be a faithful normal conditional expectation and
\(0\ne T\in A\) satisfy \(\Lat_A(T)=\{0,1\}\). Suppose there exist
contractions \(d_k\in A\) and polynomials \(f_k\in\C[z]\) such that
\begin{align}
 d_kxd_k^*&\uw E(x)\qquad(x\in M),\label{eq:averaging}\\
 \norm{f_k(T)-T^2d_k}&\longrightarrow0.\label{eq:poly}
\end{align}
Then \(\Lat_M(T)=\{0,1\}\).
\end{proposition}

\begin{proof}
Fix a nonzero \(p\in\Lat_M(T)\). Since \(Tp=pTp\),
\[
 TpT^*=pTpT^*p\le\norm{T}^2p.
\]
Put \(b=E(p)\). Faithfulness gives \(b\ne0\), and bimodularity gives
\(TbT^*\le\norm{T}^2b\). Compressing by \(1-s(b)\) yields
\((1-s(b))Tb^{1/2}=0\). Thus \(s(b)\in\Lat_A(T)\) and \(s(b)=1\).
The projection onto the closure of the range of \(T\) is
\(s(TT^*)\in A\). Its range is invariant under \(T\), so \(s(TT^*)=1\)
as well.

As \(f_k\) involves no adjoints, \((1-p)f_k(T)p=0\). It follows from
\eqref{eq:poly} that \(Y_k=(1-p)T^2d_kp\) tends to zero in norm.
Using \eqref{eq:averaging} for \(x=p\), we obtain
\[
 Y_kY_k^*=(1-p)T^2(d_kpd_k^*)(T^*)^2(1-p)
 \uw (1-p)T^2b(T^*)^2(1-p).
\]
The limit is zero, whence \((1-p)T^2b^{1/2}=0\).
Both \(T\) and \(b^{1/2}\) have dense range. Their product
\(T^2b^{1/2}\) has dense range, and consequently \(p=1\).
\end{proof}

\paragraph{The binary representation.}
We recall the part of \cite[\S\S2--5]{chan} that is used here.
Set \(S=\{-1,1\}^{\N}\) and let \(E_0\) be the equivalence relation
of eventual agreement. Let \(\rho\) be an ergodic Borel probability
measure quasi-invariant under finite coordinate flips. Denote the
corresponding von Neumann algebra of the relation by
\(P_\rho=L(E_0,\rho)\) and the diagonal by \(D_\rho=L^\infty(S,\rho)\).
The diagonal is Cartan, that is, it is maximal abelian, is expected,
and its unitary normalizer generates \(P_\rho\). One can use the
untwisted Feldman--Moore representation \cite{fm}. For two words
\(b,c\) of length \(m\), the partial transformation replacing the
prefix \(c\) by \(b\) gives a matrix unit \(e_{bc}\). These prefix
matrix algebras generate \(P_\rho\). Indeed their diagonals generate
\(D_\rho\), and each finite flip is a sum of prefix matrix units.
At the \(j\)-th binary coordinate write
\[
 X_j=\begin{pmatrix}0&1\\1&0\end{pmatrix}_{\!j},
 \qquad Z_j=\begin{pmatrix}1&0\\0&-1\end{pmatrix}_{\!j}
\]
in the order \(+,-\).

The construction of \(a\) groups the tensor sites of \(\cA\) into
successive blocks of dimensions \(D_j=2k_j\), where \(D_j\ge4\) is a
power of two. In \(\C^{D_j}\) choose the identification with
\(\C^2\otimes\C^{k_j}\) that sends
\begin{equation}\label{eq:endpoints}
 \frac{e_0\pm e_{D_j-1}}{\sqrt2}\ \longmapsto\ e_\pm\otimes w_j
\end{equation}
for fixed unit vectors \(w_j\in\C^{k_j}\). Let
\(K=\bigotimes_{j\ge1}^{w_j}\C^{k_j}\) be the incomplete Hilbert
tensor product based at the \(w_j\)'s. It is separable and infinite
dimensional. Let \(r_j\) act by the projection onto \(\C w_j\) at site
\(j\) and by the identity elsewhere on \(K\). Since each tensor with
finitely many deviations from the reference sequence is eventually
fixed, \(r_j\sot1\).

By \cite[Prop.~3.2 and Lemmas~4.1 and 5.1]{chan}, the signed
representation \(\pi_\rho\) of \(\cA\) gives
\begin{equation}\label{eq:base}
 T_\rho=\pi_\rho(a),\qquad
 W^*(T_\rho)=A_\rho=P_\rho\vot\B(K),\qquad
 \Lat_{A_\rho}(T_\rho)=\{0,1\}.
\end{equation}
In this representation local matrices act in the coordinates
\eqref{eq:endpoints}. To recall why the lattice in \eqref{eq:base}
is trivial, the direct integral has one fiber for each sign sequence.
The fiber operators have no nontrivial closed invariant subspaces.
A projection in the represented algebra is decomposable, so an invariant
projection acts fiberwise as \(0\) or \(1\) almost everywhere. It is
therefore central in the represented algebra, which is a factor by
ergodicity. This argument applies inside \(A_\rho\). A projection in
a larger factor need not be decomposable in these coordinates.

\paragraph{Opposite values at the endpoints.}
We need an approximation by ordinary polynomials in \(T_\rho\).
The generation assertion in \eqref{eq:base} alone only gives
approximants involving adjoints.

\begin{lemma}\label{lem:split}
There are polynomials \(f_j\in\C[z]\), independent of \(\rho\), for which
\begin{equation}\label{eq:endpointapprox}
 \norm{f_j(T_\rho)-T_\rho^2(X_j\otimes r_j)}\longrightarrow0.
\end{equation}
\end{lemma}

\begin{proof}
Write \(t_j\) for the prefix matrices of \cite[\S2]{chan}, viewed in
\(\cA\), with \(t_0=0\). A cyclic nilpotent contraction \(t\) on a
\(d\)-dimensional space has minimal polynomial \(z^d\). Thus every
\(b\in I_1(t)=\{b\in t^2\C[t]:\norm b\le1\}\) has a unique expression
\(b=\sum_{\ell=2}^{d-1}b_\ell t^\ell\). Put
\[
 L(t)=\max\left\{1,\ \sup_{b\in I_1(t)}
                   \sum_{\ell=2}^{d-1}\ell|b_\ell|\right\}.
\]
With the step tolerances \(\tau_j\) from \cite[(2.2)--(2.3)]{chan}
we have
\begin{equation}\label{eq:budget}
 \norm{a-t_j}\le2\tau_{j+1},\qquad
 \Gamma_j=24L(t_{j-1})\tau_j\longrightarrow0.
\end{equation}
Let \(\Delta_j\) be the difference of the first and last coordinate
projections at site \(j\). Use the Split estimate of
\cite[Lem.~3.2(c)]{claude} in the padded construction of
\cite[\S2]{chan}, with \(b_-=t_{j-1}^2\) and \(b_+=-t_{j-1}^2\).
Both are in \(I_1(t_{j-1})\). It gives \(f_j(t_j)\in I_1(t_j)\) with
\[
                  \norm{f_j(t_j)-t_{j-1}^2\Delta_j}\le\Gamma_j.
\]
Choose \(f_j\) in its unique degree-restricted form. Telescoping
powers of contractions yields
\begin{align*}
 \norm{f_j(a)-a^2\Delta_j}
 &\le L(t_j)\norm{a-t_j}+\Gamma_j+2\norm{a-t_{j-1}}\\
 &\le \Gamma_{j+1}/12+\Gamma_j+4\tau_j\longrightarrow0 .
\end{align*}
Finally \(\Delta_j\) exchanges the two vectors on the left of
\eqref{eq:endpoints} and kills their orthogonal complement.
Thus \(\pi_\rho(\Delta_j)=X_j\otimes r_j\), as required.
\end{proof}

\begin{proposition}\label{prop:reduce}
Let \(P\subset B\) be expected, and suppose that a normal isomorphism
\(\beta:P_\rho\to P\) and a strictly increasing sequence \(j_k\)
satisfy
\begin{equation}\label{eq:flip}
 \beta(X_{j_k})\,x\,\beta(X_{j_k})\uw E_P(x)
 \qquad (x\in B).
\end{equation}
Then \(T=(\beta\vot\id)(T_\rho)\) has only trivial invariant projections
in \(B\vot\B(K)\), and \(W^*(T)=P\vot\B(K)\).
\end{proposition}

\begin{proof}
Put \(u_k=\beta(X_{j_k})\). Testing \eqref{eq:flip} on matrix entries
over \(B\) gives
\[
 (u_k\otimes1)x(u_k\otimes1)\uw(E_P\vot\id)(x),
 \qquad x\in B\vot\B(K),
\]
by uniform boundedness and norm density of finite matrix corner
functionals in the predual. Since \(1\otimes r_{j_k}\sot1\), compressing
this bounded sequence on both sides by \(1\otimes r_{j_k}\) preserves
the limit, as one sees on vector functionals. Consequently
\(d_k=u_k\otimes r_{j_k}\) satisfies \eqref{eq:averaging} for
\(E=E_P\vot\id\). Lemma~\ref{lem:split} gives \eqref{eq:poly} along
the same subsequence. Now use \eqref{eq:base} and
Proposition~\ref{prop:transfer}.
\end{proof}

\begin{proof}[Proof of Theorem~\ref{thm:proper} for type \(\II_\infty\)]
Write \(M=B\vot\B(K)\) for a \(\II_1\) factor \(B\) with separable
predual, by taking a finite corner and countably many equivalent
copies of its unit. Choose a coarse hyperfinite subfactor \(P\subset B\)
by \cite[Thm.~1.1]{coarse}. Use the fair product measure for \(\rho\)
and identify \(P_\rho\) with \(P\) in its tracial tensor coordinates.

The \(X_j\) are traceless selfadjoint unitaries which converge
ultraweakly to zero and commute eventually with every prefix matrix.
Thus conjugation by \(X_j\) tends strongly to the identity on \(L^2(P)\).
On \(L^2(B)\ominus L^2(P)\) it tends weakly to zero by the same
factorization of matrix coefficients as in \eqref{eq:coarse}.
It follows that \(X_jxX_j\uw E_P(x)\) for every \(x\in B\), by density
of \(L^2(B)\) in \(L^1(B)\) and uniform boundedness. Apply
Proposition~\ref{prop:reduce}. The resulting representation of
\(\cA\) is injective by simplicity.
\end{proof}

\section{Choosing binary flips in an expected subfactor}\label{sec:signs}

We next prove \eqref{eq:flip} under a hypothesis on a Cartan
subalgebra. We do not require the Cartan subalgebra to be regular in
the ambient algebra.

\begin{proposition}\label{prop:cartan}
Let \(B\) have separable predual and let \(P\subset B\) be an expected
hyperfinite factor of type \(\II\) or \(\III\). Suppose \(D\subset P\)
is Cartan in \(P\) and \(D'\cap B=D\). Then there are a measure \(\rho\)
as in Section~\ref{sec:criterion}, a normal isomorphism
\(\beta:P_\rho\to P\), and indices \(j_k\) satisfying \eqref{eq:flip}.
\end{proposition}

The proof has three steps. We first choose binary coordinates for the
pair \((P,D)\). We then select signs on disjoint blocks of coordinates.
Finally we realize all the selected signs as images of site flips under
one isomorphism.

\paragraph{Independent fair coordinates.}
We may identify \((P,D)\) with \((P_\rho,D_\rho)\) so that the even
coordinates are independent fair signs and are independent of the odd
coordinates. To see this, write \(m\) for the fair product probability
on \(S\). In type \(\II_1\) take \(\rho=m\). In type \(\II_\infty\)
interleave a probability assigning positive mass to every point of a
single \(E_0\)-class on the odd coordinates and \(m\) on the even
coordinates. The algebra of the single class is \(\B(\ell^2)\).

For type \(\III\), take an ergodic quasi-invariant \(\nu\) with
\(L(E_0,\nu)\cong P\) as in \cite[\S4 and Prop.~5.2]{chan}.
Interleave \(\nu\) on the odd coordinates and \(m\) on the even ones.
In all cases the interleaved relation is the product of the two tail
relations. The corresponding algebras and diagonals are spatial tensor
products by the product of their regular representations. In type
\(\III\) this gives \(P\vot R\cong P\), since every amenable non-type-I
factor with separable predual absorbs \(R\) (see \cite[\S6]{hmv}).
The measure \(\rho\) is quasi-invariant and ergodic, the latter also
following from factoriality. By Cartan conjugacy for hyperfinite
factors \cite{cfw}, the isomorphism can be chosen to carry \(D_\rho\)
onto \(D\). We use this initial identification until the last step
of the proof.

Let \(E_D^P\) be the canonical expectation onto \(D\) in these coordinates
and set
\[
 \varphi=\rho\circ E_D^P\circ E_P,\qquad
 \HH=L^2(B,\varphi),\qquad
 \HH_P=\overline{P\Omega},\qquad \HH_0=\HH\ominus\HH_P,
\]
where \(\Omega\) is the cyclic vector. The state \(\varphi\) is faithful
and normal, \(D\subset B_\varphi\), and the orthogonal projection
onto \(\HH_P\) sends \(x\Omega\) to \(E_P(x)\Omega\).
For \(d\in B_\varphi\), the right action \((x\Omega)d=xd\Omega\) is
bounded and commutes with the left action. Both actions of
\(P\cap B_\varphi\) leave \(\HH_P\) and \(\HH_0\) invariant.

\begin{lemma}\label{lem:averages}
Let \(F_n\) be increasing finite-dimensional unital subalgebras of
\(P\cap B_\varphi\), and put \(F=(\bigcup_n F_n)''\).
If \(F'\cap B\subset P\), then the orthogonal projections onto
\(F_n\)-central vectors tend strongly to zero on \(\HH_0\).
\end{lemma}

\begin{proof}
The projection is given by averaging \(\xi\mapsto u\xi u^*\) over
\(\U(F_n)\) with normalized Haar measure. For \(x\in\ker E_P\), the
same average of \(uxu^*\) lies in \(\ker E_P\) and has norm at most
\(\norm x\). Every ultraweak cluster point belongs to
\(F'\cap B\) and hence vanishes. The projections decrease, so their
strong limit vanishes on \(x\Omega\). Such vectors are dense in
\(\HH_0\).
\end{proof}

\begin{lemma}\label{lem:signs}
There are even indices \(0=j_0<j_1<\cdots\) and signs \(h_k\in D\)
depending only on the coordinates \(j_{k-1}+1,\ldots,j_k-1\) such that
\(u_k=Z_{j_k}h_k\) satisfies
\begin{equation}\label{eq:sign}
                       u_k x u_k\uw E_P(x)\qquad(x\in B).
\end{equation}
\end{lemma}

\begin{proof}
Fix \(m\ge0\) and write \(D_{>m}\) for the diagonal generated by the
coordinates after \(m\). The maximal abelianness of \(D\) in \(B\)
implies
\begin{equation}\label{eq:tail}
                       D_{>m}'\cap B\subset P.
\end{equation}
Indeed let \(e_{ab}\) be the matrix units for the first \(m\) sites.
For \(x\in D_{>m}'\cap B\), the element \(e_{aa}xe_{bb}e_{ba}\)
commutes with the diagonal on the prefix and with \(D_{>m}\).
It belongs to \(D'\cap B=D\). Multiplication on the right by \(e_{ab}\)
and summation over \(a,b\) give \(x\in P\).

For \(n>m\) let \(p_a\) denote the cylinder projections indexed by words
on \((m,n]\). By \eqref{eq:tail} and Lemma~\ref{lem:averages} applied to
the algebra they span, for \(\xi\in\HH_0\) we have
\begin{equation}\label{eq:pinch}
 Q_{m,n}\xi:=\sum_a p_a\xi p_a\longrightarrow0,\qquad
 \max_a\norm{p_a\xi}\longrightarrow0
 \quad(n\to\infty).
\end{equation}
For the second limit, if there are \(l\) even sites in \((m,n]\), each
cylinder has measure at most \(2^{-l}\). The restriction of the vector
functional of \(\xi\) to \(D\) is absolutely continuous with respect to
\(\rho\). This argument allows arbitrary dependence among the odd sites.

Take \(n\) odd and put \(z=Z_{n+1}\). Let \(\epsilon_a\) be independent
uniform random signs, one for each word, and put
\[
 h=\sum_a\epsilon_a p_a,\qquad u=zh,\qquad
 S_{\xi,\eta}=\ip{u\xi u}{\eta},\qquad \xi,\eta\in\HH_0 .
\]
Writing \(c_{ab}=\ip{z p_a\xi p_b z}{\eta}\), we have
\(S_{\xi,\eta}=\sum_{a,b}\epsilon_a\epsilon_b c_{ab}\).
The diagonal terms give
\[
 |\E S_{\xi,\eta}|=|\ip{z Q_{m,n}\xi z}{\eta}|
                    \le\norm{Q_{m,n}\xi}\,\norm{\eta}.
\]
For any ordering of the words, the products
\(\epsilon_a\epsilon_b\), \(a<b\), are pairwise orthogonal in probability
\(L^2\). The vectors \(zp_a\xi p_bz\) lie in \(p_a\HH p_b\), so that
\begin{align}
 \E|S_{\xi,\eta}-\E S_{\xi,\eta}|^2
 &=\sum_{a<b}|c_{ab}+c_{ba}|^2 \notag\\
 &\le 2\sum_{a,b}\norm{p_a\xi p_b}^2\norm{p_a\eta p_b}^2
 \le 2\max_a\norm{p_a\xi}^2\,\norm{\eta}^2.\label{eq:variance}
\end{align}
Thus \(\E|S_{\xi,\eta}|^2\to0\) by \eqref{eq:pinch}.

Choose a countable dense family of pairs in the unit ball of
\(\HH_0\) times itself. At step \(k\) take \(m=j_{k-1}\). Choose an odd
\(n>m\) sufficiently large that the expected sum of
\(|S_{\xi,\eta}|^2\) over the first \(k\) pairs is less than \(2^{-k}\).
Fix a realization with sum less than \(2^{-k}\) and set \(j_k=n+1\),
\(h_k=h\). By density, \(\xi\mapsto u_k\xi u_k\) converges weakly to
zero on \(\HH_0\). On \(\HH_P\) it converges strongly to the identity
since it eventually fixes \(y\Omega\) for every prefix matrix \(y\).
Consequently \(u_kxu_k\Omega\) converges weakly to \(E_P(x)\Omega\).
The sequence of operators is bounded and \(\Omega\) is separating,
so every ultraweak cluster point equals \(E_P(x)\).
\end{proof}

\begin{proof}[Proof of Proposition~\ref{prop:cartan}]
It remains to realize the signs in Lemma~\ref{lem:signs} by changing
the initial isomorphism \(P_\rho\to P\). At the last coordinate
\(j=j_k\) of the \(k\)-th block use the unitary
\[
 H_j=2^{-1/2}\begin{pmatrix}1&1\\1&-1\end{pmatrix}_{\!j}.
\]
Put
\[
 p_\pm=(1\pm h_k)/2,\qquad W_k=p_++p_-X_j,\qquad V_k=W_kH_j .
\]
The projections \(p_\pm\) commute with the full matrix algebra at
site \(j\), as their coordinates precede \(j\). Thus \(W_k\) is
a selfadjoint unitary. Since \(H_jX_jH_j^*=Z_j\) and
\(X_jZ_jX_j=-Z_j\),
\begin{equation}\label{eq:change}
                 V_kX_{j_k}V_k^*=h_kZ_{j_k}=u_k.
\end{equation}

The even-coordinate algebra is tracial for \(\varphi|_P\) and is a
tensor component independent of the odd coordinates. Thus \(H_j,X_j\)
belong to \(P_{\varphi|_P}\), as do \(p_\pm\) since \(D\subset B_\varphi\).
Every \(V_k\) therefore preserves \(\varphi|_P\) by conjugation.
The blocks are disjoint, so on each prefix matrix conjugation by
\(V_1\cdots V_l\) is eventually constant as \(l\to\infty\).
This defines an automorphism \(\alpha\) on the union of the prefix
algebras, with inverse obtained using \(V_k^*\). It extends normally
to \(P\), since \(y\Omega\mapsto\alpha(y)\Omega\) extends to a unitary
on \(\HH_P\) implementing it.
Composing the initial identification with this one automorphism
gives \(\beta\) by \eqref{eq:change} and \eqref{eq:sign}.
\end{proof}

\section{Expected subfactors of type III factors}\label{sec:structure}

We now construct the pair \(D\subset P\) needed in
Proposition~\ref{prop:cartan}. The two cases differ in the way we
obtain a diagonal that remains maximal abelian in the ambient factor.

\begin{lemma}\label{lem:cartandiag}
Suppose \(B\) has separable predual and \(P\subset B\) is an expected
hyperfinite \(\II_1\) subfactor with \(P'\cap B=\C1\).
There is a Cartan subalgebra \(D\) of \(P\) with \(D'\cap B=D\).
\end{lemma}

\begin{proof}
Put \(\varphi=\tau_P\circ E_P\), so that \(P\subset B_\varphi\).
Use \(\HH,\HH_P,\HH_0,\Omega\) as in Section~\ref{sec:signs} for this
state. Identify \(P\) with the tracial infinite tensor product of
\(M_2(\C)\)'s. Write \(P_{\le m}\) for the first \(m\) sites,
\(P_{>m}\) for the remaining sites, and \(F_{m,n}\) for the matrix
algebra on sites \(m+1,\ldots,n\). We have
\[
                      P_{>m}'\cap B=P_{\le m}.
\]
Indeed the multiplication map identifies \(B\) with
\(P_{\le m}\vot(P_{\le m}'\cap B)\), and the matrix entries of an
element commuting with \(P_{>m}\) lie in \(P'\cap B\).
For a finite-dimensional algebra \(F\subset P\), let \(Q_F\) denote
the projection onto the \(F\)-central vectors in \(\HH\).
By Lemma~\ref{lem:averages}, for fixed \(m\),
\(Q_{F_{m,n}}\xi\to0\) for all \(\xi\in\HH_0\).

Let \(F=F_{m,n}\cong M_d(\C)\), \(d=2^{n-m}\), and take a diagonal
\(C\) of \(F\). Normalized Haar measure on \(\U(F)\) gives
\begin{equation}\label{eq:haar}
 \int_{\U(F)} Q_{uCu^*}\,du
       =Q_F+\frac1{d+1}(1-Q_F).
\end{equation}
To see this, the commuting left and right representations give a
representation of \(F\otimes F^{\mathrm{op}}\cong M_{d^2}(\C)\).
It is a multiple of the usual matrix bimodule with Hilbert--Schmidt
norm. On one copy, \(Q_C\) is projection onto the diagonal matrices
and \(Q_F\) is projection onto the scalars. The average in
\eqref{eq:haar} is identity on the scalars and commutes with unitary
conjugation. The conjugation representation on the traceless matrices
is irreducible. Indeed an invariant subspace there is an ideal of
\(\mathfrak{sl}_d(\C)\), by differentiating conjugation and taking
complex linear combinations. The trace of the diagonal projection
on that subspace of traceless matrices is \(d-1\), giving the ratio
\((d-1)/(d^2-1)\).

Choose a dense sequence \((\xi_l)\) in the unit ball of \(\HH_0\).
Starting at \(m=0\), at step \(k\) choose \(n>m\) and a diagonal \(C_k\)
of \(F_{m,n}\) such that
\[
                     \sum_{l=1}^k\norm{Q_{C_k}\xi_l}^2<2^{-k}.
\]
Such a choice follows by averaging this sum in \eqref{eq:haar} and
letting \(n\to\infty\) for the fixed starting point \(m\). Start the
next block at \(n\). The product diagonal \(D=\bigvee_k C_k\) is
Cartan in \(P\). Indeed the trace-preserving expectations onto successive
prefix blocks take any element of \(D'\cap P\) into their diagonals
and converge in \(L^2\) to that element. The local permutation
unitaries and the diagonal generate all the prefix blocks.

The projections \(Q_{C_k}\) converge strongly to zero on \(\HH_0\)
by the choice of the dense sequence. If \(x\in D'\cap B\), then
\((x-E_P(x))\Omega\in\HH_0\) is fixed by every \(Q_{C_k}\), since
\(D\subset B_\varphi\). Hence \(x=E_P(x)\in P\), and \(x\in D\).
\end{proof}

\begin{proposition}\label{prop:structure}
Let \(B\) be a type \(\III\) factor with separable predual. There exist
an expected hyperfinite subfactor \(P\subset B\) of type \(\II\) or
\(\III\) and a Cartan subalgebra \(D\subset P\) such that
\(D'\cap B=D\). For type \(\III_\lambda\) with \(0<\lambda\le1\),
one may choose \(P\) of type \(\II_1\).
\end{proposition}

\begin{proof}
We treat the three cases separately.

\smallskip
\noindent\emph{Type \(\III_\lambda\), \(0<\lambda<1\).}
By Connes \cite[Thm.~4.2.6 and proof of Thm.~4.3.2(a)]{connes},
there is a faithful normal state \(\psi\) on \(B\) such that
\[
 \sigma_{2\pi/|\log\lambda|}^{\psi}=\id,\qquad
 (B_\psi)'\cap B=\C1.
\]
Apply \cite[Thm.~5.5]{ahhm} to the identity inclusion \(B\subset B\).
The second assertion gives an expected hyperfinite \(\II_1\)
subfactor \(P\) with \(P'\cap B=\C1\). Lemma~\ref{lem:cartandiag}
gives \(D\).

\smallskip
\noindent\emph{Type \(\III_1\).}
Here we use the bicentralizer theorem of Houdayer and Marrakchi
\cite[Thm.~C]{hm}. For a faithful normal state \(\psi\) on \(B\), the
bicentralizer \(\mathrm B(B,\psi)\) is \(\C1\).
The last assertion of \cite[Thm.~C]{ahhm} for the identity inclusion
then supplies an irreducible expected hyperfinite \(\II_1\) subfactor
of \(B\). Apply Lemma~\ref{lem:cartandiag} again.

\smallskip
\noindent\emph{Type \(\III_0\).}
We use the construction in the type \(\III_0\) part of the proof of
\cite[Thm.~10.17, p.~70 of the preprint]{mar}, applied to \(B\subset B\).
The bicentralizer hypothesis there holds by \cite[Thm.~E(2)]{mar}.
We specify the features of the construction that are needed for the
Cartan condition. They come from the discrete decomposition of Connes
\cite[\S5.3]{connes} and the construction of Popa
\cite[Cor.~3.4]{popa85}.

Write \(B=Q\rtimes_\theta\Z\), where \(Q\) is a type \(\II_\infty\)
von Neumann algebra and the induced transformation of the center is
essentially free and ergodic. The cited proof gives an expected
hyperfinite \(\II_\infty\) subalgebra \(Q_0\subset Q\) and a Cartan
subalgebra \(D\) of \(Q_0\) with \(Z(Q_0)=Z(Q)\). A perturbation
\(\theta'=\Ad(v)\circ\theta\), \(v\in\U(Q)\), leaves \(Q_0\) and \(D\)
globally invariant. The diagonal is selected there to satisfy
\begin{equation}\label{eq:core}
 D'\cap c(B)=D\vee\big(Q'\cap c(B)\big),
\end{equation}
where \(c(B)\) denotes the continuous core.

We first deduce \(D'\cap Q=D\). As in the cited proof, \(Q\) is
semifinite and expected in \(B\), hence expected in \(c(B)\).
For instance one can form the core using a faithful normal semifinite
trace on \(Q\) composed with \(E_Q\). The expectation onto \(Q\) then
extends to the crossed products, with image
\(Q\vot L(\mathbb R)\), and one can slice by a normal state on
\(L(\mathbb R)\). An expectation \(c(B)\to Q\) maps \(Q'\cap c(B)\)
into \(Z(Q)\subset D\). The two algebras on the right of
\eqref{eq:core} commute, so finite sums of their products are
ultraweakly dense in their join. Bimodularity and normality now give
\(D'\cap Q\subset D\).

Let \(w\) implement \(\theta'\) in \(B\). Since \(Z(Q)\subset D\), if
\(x\in D'\cap B\) then its Fourier coefficient \(x_n=E_Q(xw^{-n})\)
satisfies
\[
                    z x_n=x_n(\theta')^n(z),\qquad z\in Z(Q).
\]
For \(n\ne0\) the central support of \(x_n\) is supported on the fixed
points of the \(n\)-th power of the transformation of the center.
Essential freeness gives \(x_n=0\). Thus \(x\in Q\), whence
\(D'\cap B=D\).

Set \(P=Q_0\rtimes_{\theta'}\Z\subset B\). It is hyperfinite since
\(Q_0\) is hyperfinite and \(\Z\) is amenable. Its center is scalar
by the same Fourier argument and ergodicity on \(Z(Q_0)=Z(Q)\).
The normalizers of \(D\) in \(Q_0\), together with \(w\), generate \(P\).
The diagonal is expected in \(B\) by composing the expectations onto
\(Q,Q_0,D\), and hence is Cartan in \(P\).

For completeness, let \(\varphi\) be a faithful normal state on \(D\)
composed with the expectation from \(B\) onto \(D\). Then
\(D\subset B_\varphi\). For any \(u\in\U(P)\) normalizing \(D\),
\(u^*\sigma_t^\varphi(u)\in D'\cap B=D\), since \(\sigma_t^\varphi\)
fixes \(D\) pointwise. Thus \(P\) is globally invariant under
\(\sigma^\varphi\) and is expected by Takesaki's theorem
\cite[Thm.~IX.4.2]{takesaki}.
Finally \(D\) is diffuse since it contains the diffuse center of \(Q\).
A diffuse maximal abelian subalgebra of a type I factor cannot be
normally expected. Indeed, partition the identity in that algebra so
that the components of a given unit vector have squared norms at most
\(\varepsilon\). The expectation of its rank-one projection has norm
at most \(\varepsilon\), by compressing to the pieces. This would
annihilate all rank-one projections, contradicting normality.
Hence \(P\) is of type \(\II\) or \(\III\).
\end{proof}

\begin{proof}[Completion of the proofs of Theorems~\ref{thm:proper} and~\ref{thm:main}]
Let \(M\) have type \(\III\) and separable predual. Write
\(M\cong B\vot\B(K)\) with \(B\cong M\) and \(K\) as in
Section~\ref{sec:criterion}. Indeed \(M\) admits isometries \(v_i\)
with orthogonal ranges summing to \(1\), and the map on matrix units
\(x\otimes e_{ij}\mapsto v_i x v_j^*\) gives the isomorphism.

Choose \(D\subset P\subset B\) by Proposition~\ref{prop:structure}.
Proposition~\ref{prop:cartan} gives a measure \(\rho\) and an
isomorphism \(\beta\) satisfying \eqref{eq:flip}. Use the embedding
\[
               \iota=(\beta\vot\id)\circ\pi_\rho
                     \colon\cA\longrightarrow B\vot\B(K).
\]
It is injective since \(\cA\) is simple. By Proposition~\ref{prop:reduce},
\(\Lat_M(\iota(a))=\{0,1\}\) and \(W^*(\iota(a))=P\vot\B(K)\).
The latter subfactor is hyperfinite and expected, and is of type
\(\II_\infty\) when \(P\) is of type \(\II_1\). The norms of all powers
of \(a\) are preserved. This proves the type \(\III\) assertion.
The \(\II_1\) and \(\II_\infty\) cases were proved in
Sections~\ref{sec:finite} and~\ref{sec:criterion}, respectively.
\end{proof}

\section{The separability assumption}\label{sec:separability}

Theorem~\ref{thm:main} cannot hold for all factors if separability
of the predual is dropped. For example, Fang and Hadwin
\cite{fh} showed that every operator in a tracial ultrapower of a
\(\II_1\) factor admits a nested family of invariant projections of
all traces in \([0,1]\). The following example gives reducing
projections in each type under consideration.

\begin{proposition}\label{prop:nonsep}
For each of the types \(\II_1,\II_\infty,\III_\lambda\)
\((0\le\lambda\le1)\) there is a factor with a faithful normal state
and nonseparable predual in which every operator commutes with a
nontrivial projection.
\end{proposition}

\begin{proof}
Let \(B\) be a factor of the required type with separable predual,
and let \(I\) be uncountable. Form the tracial tensor product
\[
 R_I=\mathop{\overline{\bigotimes}}\limits_{i\in I}
              (M_2(\C),\tr_2),\qquad M=B\vot R_I .
\]
The expectations onto finite tensor subproducts send central elements
of \(R_I\) to scalars. Density in \(L^2\) gives factoriality, and
the matrix subalgebras have unbounded dimensions. Thus \(R_I\) is a
\(\II_1\) factor. Tensoring with a finite factor preserves the indicated
type, including the type \(\III\) parameter
\cite[Cor.~3.2.8]{connes}. The product of any faithful normal state
of \(B\) with the trace of \(R_I\) is faithful and normal. The single-site
traceless flips give an uncountable orthonormal family in its GNS space.

For \(x\in M\), approximate its GNS vector by a sequence of finite
sums of elementary tensors with finite support in \(I\). Their supports
have countable union \(J\). The state-preserving expectation onto
\(B\vot R_J\) fixes \(x\) because its GNS projection fixes this vector
and the state is faithful. A rank-one projection in any coordinate
\(i\in I\setminus J\), extended by identities, commutes with \(x\).
\end{proof}

\paragraph*{Formal verification.}
A companion Lean~4 formalization of the mathematical arguments, modulo
explicitly documented reference results and model identifications, is
available at the
\loc{https://github.com/tkchan-math/relative-invariant-subspaces-lean}{GitHub repository}.

\paragraph*{Use of artificial intelligence.}
The author made extensive use of OpenAI's Codex in developing and
examining the proofs, checking references, drafting and revising the
manuscript, and preparing the Lean~4 formalization. The author takes
responsibility for the mathematical claims and the text.

\end{document}